\documentclass[11pt,twoside]{amsart}
\usepackage[english]{babel}
\usepackage{amsmath, amsthm, amssymb, amsfonts, cite}
\usepackage{latexsym}
\usepackage{graphicx}
\usepackage{pdfpages}
\usepackage {bm}
\usepackage {indentfirst}

\usepackage[pagebackref,colorlinks=true,linkcolor=blue,citecolor=blue,urlcolor=red, hypertexnames=true]{hyperref}

\advance\hoffset by -1.5cm

\newcommand{\Span}{\mathop{\rm span}}
\newcommand{\Dim}{\mathop{\rm dim}}

\newcommand{\C}{\mathbb{C}}
\newcommand{\N}{\mathbb{N}}

\newcommand{\Z}{\mathbb{Z}}

\newcommand{\B}{\mathcal{B(H)}}
\newcommand{\R}{\mathcal{R}}
\newcommand{\n}{\mathcal{N}}
\newcommand{\h}{\mathcal{H}}
\newcommand{\m}{\mathcal{M}}
\newcommand{\ka}{\mathcal{K}}

\newtheorem{example}{Example}[section]
\newtheorem{theorem}[example]{Theorem}
\newtheorem{lemma}[example]{Lemma}

\newtheorem{proposition}[example]{Proposition}

\theoremstyle{definition}
\newtheorem{remark}[example]{Remark}
\theoremstyle{plain}

\numberwithin{equation}{section}

\newcommand{\E}{\mathcal{E}}
\newcommand{\F}{\mathcal{F}}

\title[Hereditary Wold decompositions]{Hereditary Wold decompositions for expansive\\
three-concave operators}
\author[L. Suciu]{Laurian Suciu}
\address{Department of Mathematics and Informatics,\newline
  \hspace*{\parindent}``Lucian Blaga'' University of Sibiu, Sibiu, Romania}
\email{laurians2002@yahoo.com}
\date{}

\begin{document}

\begin{abstract}
Every expansive $3$-concave operator with finite-dimensional cokernel in a
Hilbert space admits a Wold-type decomposition on each closed invariant
subspace. The proof uses the codimensions of the ranges of the powers of
the operator to bound a finite Gram determinant on each analytic
restriction. Also we give an example of an analytic expansive strict
$3$-isometry with infinite-dimensional cokernel, whose wandering subspace fails to
generate.
\end{abstract}
\maketitle

\section{Introduction}\label{sect:intro}

The classical Wold decomposition separates an isometry into a unitary
operator on a reducing subspace (usually called hyperrange) and a
unilateral shift generated by the kernel of its adjoint. For operators
satisfying higher-order norm inequalities, the difficulty is to show that
the wandering vectors of the restriction generate its analytic part.

Throughout the paper we consider complex Hilbert spaces. For such a space
$\h$, $\B$ denotes the $C^*$-algebra of all bounded linear operators
$T\colon\h\to\h$, where $T^*$ is the adjoint operator of $T$ and
$I=I_{\h}$ means the identity operator. For $T\in\B$, $\R(T)$ and
$\n(T)$ denote the range and the kernel of $T$, respectively.

For a closed subspace $\m\subset\h$, its orthogonal projection is
$P_{\m}\in\B$. Also, we use the notation
$\h_\infty(T)=\bigcap_{n\ge0}\R(T^n)$ for the hyperrange of $T$, while
for a subset $\E\subseteq\h$ we put
$$
[\E]_T=\bigvee_{n\ge0}T^n\E
      =\overline{\Span}\{T^n e:e\in\E,\ n\ge0\},
$$
where the bar means the closure in the norm of $\h$. We say
that $T$ is {\it analytic} if $\h_\infty(T)=\{0\}$, and that $T$ has the
{\it wandering subspace property} when $[\n(T^*)]_T=\h$. The Wold
decomposition for $T$ means the orthogonal decomposition
$\h=\h_\infty(T)\oplus[\n(T^*)]_T$, with $T$ a unitary operator on the
reducing subspace $\h_\infty(T)$.

For $T\in\B$ and an integer $m\ge1$ we define the operator
$$
\Delta_m(T)=\sum_{n=0}^{m}(-1)^{m-n}\binom{m}{n}T^{*n}T^n.
$$
Thus $\Delta_1(T)=T^*T-I$ and
$\Delta_{j+1}(T)=T^*\Delta_j(T)T-\Delta_j(T)$ for $j\ge1$. In
particular, $\Delta_2(T)=T^{*2}T^2-2T^*T+I$ and
$\Delta_3(T)=T^{*3}T^3-3T^{*2}T^2+3T^*T-I$.

The operator $T$ is {\it expansive} if $\Delta_1(T)\ge0$. Also, $T$ is
an {\it $m$-isometry} if $\Delta_m(T)=0$, and {\it $m$-concave} when
$\Delta_m(T)\le0$. For a systematic study of $m$-isometries, see \cite{AS}. At
order two, a $2$-concave operator is usually called concave. It is
expansive and, in the analytic case, its wandering subspace generates
the whole space \cite[Theorem~1]{RichterD}. The full Wold decomposition
for concave operators follows from \cite[Theorem~3.6(A)]{Shim} or from
the orbit growth criterion in \cite[Corollary~2.1]{Olo}. It holds on
every closed invariant subspace because concavity passes to restrictions.

Shimorin asked whether expansivity and $m$-concavity suffice for a Wold
decomposition when $m\ge3$ \cite[p.~185]{Shim}. Sufficient conditions
include inequalities for the canonical left inverse of a left-invertible
$m$-concave operator \cite[Theorem~5.7]{GGR} and weak concavity in the analytic case
\cite[Corollary~6.2]{CS}. For analytic $m$-isometries with $m\ge2$, the
$(m-1)$-kernel condition characterizes generation by mutually orthogonal
translates of the wandering space \cite[Theorem~4.2]{Kos}. An expansive
$3$-isometry admits the decomposition if $\n(T^*)$ is invariant under
both $T^*T$ and $T^{*2}T^2$ \cite[Theorem~3.8(i)]{Suciu}.

For an expansive operator $T$, the range $T\h$ is closed. Orthogonal
projection onto $\n(T^*)=(T\h)^\perp$ therefore identifies the
{\it cokernel} $\h/T\h$ isometrically with $\n(T^*)$.
When the cokernel is finite-dimensional, $T$ admits the Cowen--Douglas
decomposition if and only if its Cauchy dual $T'=T(T^*T)^{-1}$ admits
the Wold-type decomposition of \cite[Definition~1.2 and Proposition~3.2]{Cha}.
For an expansive $T$ quasisimilar to a unilateral shift of finite
multiplicity $d$, one has $\Dim(\m\ominus T\m)\le d$ on every closed
invariant subspace $\m$ \cite{Gam}. Here the question is whether
$\m\ominus T\m=\n((T|_{\m})^*)$ generates the analytic part of the restriction.

Theorem~\ref{te22} answers this question for every expansive $3$-concave
operator $T$ with $d=\Dim\n(T^*)<\infty$. The finiteness assumption enters through
$\Dim(\h\ominus T^n\h)=nd$ for the original operator, and the conclusion
holds for every closed invariant subspace. In particular, if $T$ is analytic and
$d=1$, every nonzero vector in $\n(T^*)$ is cyclic for $T$.

This also explains the role of expansivity in \cite[Example~3.1]{ACT}.
If the orbits of $x_1,\ldots,x_k$ span a dense subspace of $\h$, then
their projections $P_{\n(T^*)}x_1,\ldots,P_{\n(T^*)}x_k$ span
$\n(T^*)$, since $T^nx_j\in T\h$ for $n\ge1$. Thus Theorem~\ref{te22}
applies to every finitely cyclic expansive $3$-isometry. The analytic
cyclic examples in \cite{ACT} for which generation fails are expansive
on a hyperplane and decrease the norm of a vector orthogonal to it.

For left-invertible weighted shifts on rootless directed trees,
\cite{CT} characterizes the Wold-type decomposition. Every expansive $3$-concave weighted shift
on a directed tree admits it, and examples of failure on such trees
occur at order four \cite{Kujur}. Proposition~\ref{prop:ex} gives a
negative answer to Shimorin's question already at order three for general
operators. The example is an analytic strict $3$-isometry, expansive on
the whole space, with infinite-dimensional cokernel. By
\cite[Theorem~4.3]{ACT}, the subspace generated by $\n(T^*)$ then has
infinite codimension. Remark~\ref{rem:finiteinputs} identifies that
subspace as the closed span of an increasing family of invariant
subspaces on each of which Theorem~\ref{te22} applies.

\section{The main result}\label{sect:main}

The following estimate controls the powers of $T$ on $T^m\h$.
The finite-cokernel hypothesis will enter the proof of Theorem~\ref{te22}
through the codimensions of these ranges.

\begin{lemma}\label{le21}
Let $T\in\B$ be expansive and $3$-concave.
Then for every integer $m\ge2$ and $h\in\h$, $T$ satisfies the condition
\begin{equation}\label{eq21}
\|T^n(T^m h)\|\le\left(1+\frac{n}{m-1}\right)\|T^m h\|
\qquad(n\ge0).
\end{equation}
In particular, $\|T^n\|=O(n+1)$ as $n\to\infty$.
\end{lemma}

\begin{proof}
For $h\in\h$ we take the scalars
$$
u_j=\|T^jh\|^2,\qquad a_j=u_{j+1}-u_j,\qquad b_j=a_{j+1}-a_j
\qquad(j\ge0).
$$
Expansivity of $T$ gives $a_j\ge0$, and $3$-concavity yields
$b_{j+1}\le b_j$. Because a negative $b_j$ would force $a_p<0$ for all
sufficiently large $p$, we conclude that $b_j\ge0$ for each $j$. As
$a_j=\langle\Delta_1(T)T^jh,T^jh\rangle$ and
$b_j=\langle\Delta_2(T)T^jh,T^jh\rangle$, we have $\Delta_2(T)\ge0$
and $T^*\Delta_2(T)T\le\Delta_2(T)$.

Now summing first $a_{j+1}-a_j=b_j$ and then $u_{j+1}-u_j=a_j$, one
obtains for $n\ge2$,
$$
u_n=u_0+na_0+\sum_{j=0}^{n-2}(n-1-j)b_j.
$$
Since $0\le b_j\le b_0$, we immediately infer that
\begin{equation}\label{eq22}
\|T^nh\|^2\le\|h\|^2+n\langle\Delta_1(T)h,h\rangle
                  +\binom{n}{2}\langle\Delta_2(T)h,h\rangle
\qquad(h\in\h).
\end{equation}
For $n=0,1$ this estimate holds with equality. Taking the supremum
over unit vectors $h$ in \eqref{eq22} yields $\|T^n\|=O(n+1)$.

Next, for $g=T^mh$ and $m\ge2$, take $1\le j\le m$. Since $b_j=a_{j+1}-a_j$ decreases with $j$, the sequence
$(a_j)$ is concave, and hence
$$
a_j\ge\left(1-\frac{j}{m}\right)a_0+\frac{j}{m}a_m
    \ge\frac{j}{m}a_m,
$$
whereas monotonicity of $(b_i)$ leads to
$$
a_j=a_0+\sum_{i=0}^{j-1}b_i\ge j b_m.
$$
Since $\sum_{j=0}^{m-1}a_j=u_m-u_0\le u_m$, these inequalities give
$$
\frac{m-1}{2}\,a_m\le u_m,\qquad \frac{m(m-1)}{2}\,b_m\le u_m.
$$
As $a_m=\langle\Delta_1(T)T^mh,T^mh\rangle$ and
$b_m=\langle\Delta_2(T)T^mh,T^mh\rangle$, we obtain
$$
\langle\Delta_1(T)g,g\rangle\le\frac{2\|g\|^2}{m-1},\qquad
\langle\Delta_2(T)g,g\rangle\le\frac{2\|g\|^2}{m(m-1)},
$$
where $g=T^mh$, $m\ge2$. Applying \eqref{eq22} to $g$ gives
$$
\|T^ng\|^2\le
\left(1+\frac{2n}{m-1}+\frac{n(n-1)}{m(m-1)}\right)\|g\|^2
\le\left(1+\frac{n}{m-1}\right)^2\|g\|^2 ,
$$
which proves \eqref{eq21}.
\end{proof}

Now we move on to state and prove the main result of this paper.

\begin{theorem}\label{te22}
Let $T\in\B$ be an expansive and $3$-concave operator with
$\Dim\n(T^*)<+\infty$. Then for every closed invariant subspace
$\m\subset\h$ for $T$, the restriction $T|_{\m}$ admits the Wold
decomposition
$$
\m=\bigcap_{n\ge0}T^n\m\ \oplus\
    \bigvee_{n\ge0}T^n\n\big[(T|_{\m})^*\big],
$$
where the first subspace reduces $T|_{\m}$ to a unitary operator.
\end{theorem}

\begin{proof}
{\it Step~1.} Let $\m\subset\h$ be a closed invariant subspace for $T$,
and $T_0=T|_{\m}\in\mathcal{B}(\m)$. Since $T_0$ is also expansive
and $3$-concave, the subspace $\m_\infty=\bigcap_{n\ge0}T_0^n\m$ is
reducing for $T_0$, and $T_0$ is unitary on $\m_\infty$ (see
\cite[Proposition~3.4]{Shim}). Thus $\ka=\m\ominus\m_\infty$ is also invariant
for $T$, and $M=T|_{\ka}$ is an analytic operator, having in view that
$\ka_\infty=\bigcap_{n\ge1}M^n\ka\subset\ka\cap\m_\infty=\{0\}$.
Identifying $\ka$ with the second summand of $\m=\m_\infty\oplus\ka$,
we have $\n(T_0^*)=\{0\}\oplus\n(M^*)$. To obtain the Wold decomposition of $\m$
relative to $T_0$ it remains to show that
$\ka=\bigvee_{n\ge0}M^n\n(M^*)=:\m_0$.

Take $\m_0\subset\ka$ as before, $\m_1=\ka\ominus\m_0$, and let $P$
be the orthogonal projection of $\ka$ onto $\m_1$. Because
$\R(M)=\ka\ominus\n(M^*)$ and $\n(M^*)\subset\m_0$, we have
$\m_1\subset\R(M)$. As $M$ is expansive ($T$ being such), $M$ is
invertible from $\ka$ onto $\R(M)$ and its inverse $M^{-1}$ is
contractive. Hence $\|M^{-1}k\|\le\|k\|$ for $k\in\m_1$.

Define the operators $L,N\in\mathcal{B}(\m_1)$ by
$$
Lk=PM^{-1}k,\qquad Nk=PMk\qquad(k\in\m_1).
$$
In particular, $L$ is a contraction. Since $M\m_0\subset\m_0$ we have
$M(I-P)\ka\subset\m_0$. Therefore $PM(I-P)=0$, and also $PM=PMP=NP$.
For $k\in\m_1$, $NLk=PMPM^{-1}k=PMM^{-1}k=k$.
Iterating $PM=NP$ and cancelling successive pairs $NL$ yields
$PM^n=N^nP$ and $N^nL^n=I_{\m_1}$ for $n\ge0$, whence
\begin{equation}\label{eq23}
PM^nL^nk=k\qquad(k\in\m_1,\ n\ge0).
\end{equation}

Now if $L$ were isometric then
$\|k\|=\|PM^{-1}k\|\le\|M^{-1}k\|\le\|k\|$ for $k\in\m_1$. This forces
$M^{-1}k\in\m_1$, so $M^{-n}k\in\m_1$ for $n\ge1$, and finally
$k\in\bigcap_{n\ge0}M^n\ka=\{0\}$ for $k\in\m_1$, that is
$\m_1=\{0\}$. We prove that this indeed occurs, by using the above
operators, as well as the hypothesis on the dimension of $\n(T^*)$.

{\it Step~2.} Let $d=\Dim\n(T^*)<+\infty$. If $d=0$ then
$\n(T^*)=\{0\}$, that is $\R(T)=\h=\h_\infty(T)$, meaning that $T$ is
unitary on $\h$. Then the restriction of $T$ to each invariant subspace
is an isometry, to which the classical Wold theorem applies.

Suppose $d>0$. For $j\ge0$, the map
$$
h+T\h\longmapsto T^jh+T^{j+1}\h\qquad(h\in\h)
$$
takes the quotient space $\h/T\h$ onto $T^j\h/T^{j+1}\h$. This mapping
is well defined and injective because $T^jh=T^{j+1}h'$ implies $h=Th'$.
One identifies a quotient by a closed subspace with the orthogonal
complement of the subspace, by taking the orthogonal representative in
each coset. Thus each layer $T^j\h\ominus T^{j+1}\h$ has dimension $d$.

Fix an integer $n\ge2$ and set
$$
\F_n=\h\ominus T^{n+1}\h,\qquad
\E_n=T^n\F_n,\qquad V=T^n|_{\F_n}\colon\F_n\to\E_n.
$$
It is clear that
$$
\F_n=\bigoplus_{j=0}^{n}(T^j\h\ominus T^{j+1}\h).
$$
In particular $\Dim\F_n=\Dim\E_n=(n+1)d$ because $T^n$ is injective.
Choose an orthonormal basis of $d$ vectors in each layer. Together
these give an orthonormal basis $h_1,\ldots,h_{(n+1)d}$ of $\F_n$.
Then the matrix of $V^*V$ in this basis is the Gram matrix with entry
$\langle Vh_q,Vh_p\rangle$ in row $p$, column $q$. The diagonal entries
of $I_{\F_n}+V^*V$ are therefore $1+\|T^nh_p\|^2$. In layers $j=0,1$
they are at most $1+\|T^n\|^2$. For $2\le j\le n$, the condition
\eqref{eq21} gives the bound
$$
1+\|T^nh_p\|^2\le 1+\left(1+\frac{n}{j-1}\right)^2
                  \le 2\left(1+\frac{n}{j-1}\right)^2.
$$
But by Hadamard's inequality, the determinant of a positive definite
matrix is bounded by the product of its diagonal entries. In our case
$V$ is a bijection from $\F_n$ to $\E_n$, and
$V(I_{\F_n}+V^*V)=(I_{\E_n}+VV^*)V$. The two determinants are
therefore equal. Counting $d$ basis vectors in each layer gives
\begin{equation}\label{eq24}
\det(I_{\E_n}+VV^*)\le(1+\|T^n\|^2)^{2d}\,2^{(n-1)d}
      \prod_{i=1}^{n-1}\left(1+\frac{n}{i}\right)^{2d}\le e^{an}.
\end{equation}
Here the constant $a>0$ depends only on $T$ and $d$. Indeed,
$\prod_{i=1}^{n-1}(1+n/i)=\binom{2n-1}{n}\le4^n$. By the estimate
following \eqref{eq21}, the first factor grows at most polynomially in $n$.
Its logarithm is therefore bounded by $c n$ with $c$ independent of $n$.
We shall also use the estimate
\begin{equation}\label{eq25}
\|T^n(I-P_{\F_n})\|\le2
\end{equation}
obtained from \eqref{eq21}, where in this case
$1+n/((n+1)-1)=2$, and taking into account that
$\R(I-P_{\F_n})=T^{n+1}\h$.

{\it Step~3.} Suppose that the subspace $\m_1$ from Step~1 is nonzero.
By Step~1, $L$ cannot be isometric, but it is injective because
$NL=I_{\m_1}$. If $LL^*=I_{\m_1}$, then from $L(L^*L-I_{\m_1})=0$ it follows that
$L^*L=I_{\m_1}$ (by the injectivity of $L$), that is, $L$ would be
unitary. Hence $I_{\m_1}-LL^*$ is a nonzero positive operator ($L$
being a contraction).

Write $D=I_{\m_1}-LL^*$. Choose a unit vector $k_0\in\m_1$ for which
$k_1=Dk_0\ne0$. Since $0\le D\le I_{\m_1}$, we have
$0<\|k_1\|\le1$ and $D^2\le D$. Thus for $k\in\m_1$,
\begin{equation}\label{eq26}
|\langle k,k_1\rangle|^2=|\langle Dk,k_0\rangle|^2
  \le\|Dk\|^2=\langle D^2k,k\rangle\le\langle Dk,k\rangle .
\end{equation}
For each integer $s\ge2$ use the spaces $\F_s,\E_s$ from Step~2 and
put $V=T^s|_{\F_s}$. With $s$ kept fixed as $p$ varies, define
$$
C_p=VP_{\F_s}L^p\colon\m_1\to\E_s,\qquad
M_p=I_{\E_s}+C_pC_p^*\colon\E_s\to\E_s\qquad(p\ge0).
$$
Here $P_{\F_s}$ is the orthogonal projection in $\B$ onto $\F_s$
(noting that $\h\supset\m_1$). Since $C_0=V(P_{\F_s}|_{\m_1})$ and
$P_{\F_s}|_{\m_1}$ is contractive, we have $C_0C_0^*\le VV^*$.
Moreover, $C_{p+1}=C_pL$ implies
$$
M_p-M_{p+1}=C_p(I_{\m_1}-LL^*)C_p^*\ge0.
$$
Notice that if for two operators $A_1,A_2$ on a finite-dimensional
space we have $0<A_1\le A_2$, then the eigenvalues of
$A_2^{-1/2}A_1A_2^{-1/2}$ are at most one, so $\det A_1\le\det A_2$.
Thus we conclude from \eqref{eq24} that
\begin{equation}\label{eq27}
1\le\det M_p\le\det M_0\le e^{as}.
\end{equation}

Set $\rho=1-\|k_1\|^2/2\in[1/2,1)$, and choose an integer $q\ge2$ such
that $e^a\rho^{q-1}<1$. For $s\ge2$ sufficiently large let $Q_s$ be
the orthogonal projection in $\ka$ onto $M^s\ka$. These closed ranges
decrease to $\{0\}$. We have $Q_jQ_s=Q_sQ_j=Q_j$ for $j\ge s$, whence
$$
\|Q_sk_1-Q_jk_1\|^2=\|Q_sk_1\|^2-\|Q_jk_1\|^2
       \longrightarrow0\qquad(s\to\infty).
$$
So the sequence $\{Q_sk_1\}_s$ is Cauchy, therefore convergent. Its
limit lies in every closed range $M^s\ka$, hence it is zero.

Fix $n$ with $2\le s\le n\le qs$ and $k\in\m_1$. By \eqref{eq23} and
the fact that $k_1\in\m_1$ we have
$\langle k,k_1\rangle=\langle M^nL^nk,k_1\rangle$. As
$M^nL^nk\in M^s\ka$, we can replace $k_1$ by $Q_sk_1$. Now apply
\eqref{eq21} to $k'=T^sL^nk\in T^s\h$, with $m=s$ and $n-s$ instead
of $n$ in \eqref{eq21}. Since $s\ge2$ we have
$1+(n-s)/(s-1)=(n-1)/(s-1)\le2q$. Finally, we decompose $L^nk$
using $P_{\F_s}$ and use \eqref{eq25} and $\|L^n\|\le1$. We obtain
\begin{align*}
|\langle k,k_1\rangle|
 &\le\|Q_sk_1\|\,\|M^nL^nk\|
 \le 2q\|Q_sk_1\|\,\|T^sL^nk\|\\
 &\le 2q\|Q_sk_1\|\big(\|C_nk\|+2\|k\|\big).
\end{align*}
Put $H_n=I_{\m_1}+C_n^*C_n$. Since $H_n\ge I_{\m_1}$, the inverse square root $H_n^{-1/2}$ exists and is contractive. Now for the last factor in the above inequality
we use that $(x+2y)^2\le5(x^2+y^2)$. This gives a factor $20q^2$
multiplying $\|Q_sk_1\|^2\langle H_n k,k\rangle$. Substituting
$k=H_n^{-1/2}g$ we get
$\langle H_n k,k\rangle=\|g\|^2$, and the supremum of
$|\langle g,H_n^{-1/2}k_1\rangle|^2$ over unit $g$ is
$\|H_n^{-1/2}k_1\|^2$. Thus we obtain for $s\le n\le qs$,
\begin{equation}\label{eq28}
\langle H_n^{-1}k_1,k_1\rangle
 \le20q^2\|Q_sk_1\|^2\longrightarrow0\qquad(s\to\infty).
\end{equation}
Next we apply \eqref{eq26} with $k=C_n^*g$, $g\in\E_s$. This gives
$$
\langle(M_n-M_{n+1})g,g\rangle\ge|\langle g,C_nk_1\rangle|^2.
$$
On $\E_s$ set $K=M_n^{-1/2}M_{n+1}M_n^{-1/2}$ and
$b=M_n^{-1/2}C_nk_1$. Substituting $g=M_n^{-1/2}v$ yields
$\langle Kv,v\rangle\le\|v\|^2-|\langle v,b\rangle|^2$. All eigenvalues
of $K$ belong to $(0,1]$ since $0<M_{n+1}\le M_n$. If $b\ne0$, its
smallest eigenvalue is at most the value of the quadratic form at
$b/\|b\|$, hence at most $1-\|b\|^2$. The product of the remaining
eigenvalues is at most one. For $b=0$ we simply use $\det K\le1$. In
either case
$$
\frac{\det M_{n+1}}{\det M_n}=\det K\le1-\|b\|^2.
$$
The identity $M_nC_n=C_nH_n$ gives $M_n^{-1}C_n=C_nH_n^{-1}$ and
therefore
$$
C_n^*M_n^{-1}C_n=(H_n-I_{\m_1})H_n^{-1}=I_{\m_1}-H_n^{-1}.
$$
It follows that
$\|b\|^2=\|k_1\|^2-\langle H_n^{-1}k_1,k_1\rangle$. By \eqref{eq28}
choose $s$ so large that the last inner product is at most $\|k_1\|^2/2$
for every $n$ in the block. Each of the $(q-1)s$ ratios with
$s\le n<qs$ is then at most $\rho$. Thus by using \eqref{eq27} one
obtains
$$
1\le\det M_{qs}=\det M_s\prod_{n=s}^{qs-1}
  \frac{\det M_{n+1}}{\det M_n}
 \le e^{as}\rho^{(q-1)s}=(e^a\rho^{q-1})^s<1.
$$
This contradiction proves that $\m_1=\{0\}$. Hence $\ka=[\n(M^*)]_M$.
Since $\n(T_0^*)=\{0\}\oplus\n(M^*)$ and $T_0|_{\ka}=M$,
we obtain $[\n(T_0^*)]_{T_0}=\ka$ under the same identification.
Thus $\m=\m_\infty\oplus[\n(T_0^*)]_{T_0}$, as claimed.
\end{proof}

\section{A three-isometry without Wold decomposition}\label{sect:example}

The result below gives the construction of a $3$-isometry without the
wandering subspace property.

\begin{proposition}\label{prop:ex}
For every $\varepsilon>0$ there is an analytic expansive strict $3$-isometry $T$
on a separable Hilbert space $\h$ such that
\begin{equation}\label{ex31}
\Dim\n(T^*)=\aleph_0,\qquad
\bigvee_{n\ge0}T^n\n(T^*)\ne\h.
\end{equation}
Moreover, $T$ can be chosen with $\|T\|\le1+\varepsilon$ and
$0\le\Delta_2(T)\le\varepsilon\Delta_1(T)$.
\end{proposition}

\begin{proof}
We denote by $\Z$, $\N$ and $\N_0$ the sets of all integers,
nonnegative integers and positive integers, respectively.
Let $\E=\ell^2(\Z)$ with standard basis $\{e_j\}_{j\in\Z}$, and let
$U$ on $\E$ be the unitary shift given by $Ue_{j+1}=e_j$, so
$(Ux)(j)=x(j+1)$ for $x\in\E$ and $j\in\Z$.

For $n\ge1$ put $p_n=n^{3/4}$, and define the operator $E$ on $\E$ by
$$
Ee_j=
\begin{cases}
\left(1-\dfrac{p_{j+1}}{p_j}\right)e_j, & j\ge1,\\[4pt]
0, & j\le0.
\end{cases}
$$
It is bounded with $\|E\|\le1$, since
$1<p_{j+1}p_j^{-1}\le2^{3/4}<2$ for $j\ge1$.

Fix an integer $m\ge1$. Consider pairs $h=(u,v)$ where
$u=\{u_i\}_{i\ge0}$, $v=\{v_i\}_{i\ge1}$ and $u_i,v_i\in\E$,
such that
\begin{equation}\label{ex32}
v_i=Eu_i+Uv_{i+1}\qquad(i\ge1).
\end{equation}
We write $v_i=\{v_i(j)\}_{j\in\Z}$, where $v_i(j)\in\C$ is the entry
at position $j$ of the state at level $i\ge1$. For such a pair $h$ set
$d_i(h)=u_i+Uv_{i+1}$ for $i\ge0$.

Let $\h_m$ consist of all pairs $h=(u,v)$ satisfying \eqref{ex32}
for which
\begin{equation}\label{ex33}
\|h\|_m^2=m^2\sum_{i\ge0}\|u_i\|^2+\sum_{i\ge1}\|v_i\|^2
       +\frac1m\sum_{i\ge1}i\|d_i(h)\|^2<+\infty .
\end{equation}
Here the norms in the sums are those of $\E$, while the norm
$\|\cdot\|_m$
on $\h_m$ comes from the linear isometric embedding
$$
h\longmapsto
\left(\{mu_i\}_{i\ge0},\ \{v_i\}_{i\ge1},\
      \left\{\sqrt{\frac{i}{m}}\,d_i(h)\right\}_{i\ge1}\right)
$$
of $\h_m$ into
$\ell^2(\N,\E)\oplus\ell^2(\N_0,\E)\oplus\ell^2(\N_0,\E)$.
The range of this mapping is closed, because convergence in the direct
sum implies convergence at each fixed level, so the limiting entries
still satisfy \eqref{ex32} and the identities defining the third
component. Thus $\h_m$ with the inherited inner product
$\langle\cdot,\cdot\rangle_m$ becomes a separable Hilbert space.

Now define $T\colon\h_m\to\h_m$ and $C\colon\h_m\to\E$ by
\[
Th=\big((0,u_0,u_1,\ldots),(Ch,v_1,v_2,\ldots)\big),\qquad
Ch=Eu_0+Uv_1\quad(h\in\h_m).
\]
Clearly, $C$ is a bounded linear operator from $\h_m$ into $\E$. To
show that $Th\in\h_m$, we write $Th=(u',v')$. Then $u'_0=0$,
$u'_i=u_{i-1}$ for $i\ge1$, $v'_1=Ch$ and $v'_i=v_{i-1}$ for
$i\ge2$. The relation at $i=1$ reads $Ch=Eu_0+Uv_1$. At $i\ge2$ it
reads $v_{i-1}=Eu_{i-1}+Uv_i$, for $h=(u,v)$.

In addition, directly from the definition we have
\begin{equation}\label{ex34}
CTh=d_0(Th)=UCh,\qquad d_{i+1}(Th)=d_i(h)
\quad(h\in\h_m,\ i\ge0).
\end{equation}
The last sum of \eqref{ex33} for $Th$ is finite, since $d_0(h)\in\E$
and $i+1\le 2i$ for $i\ge1$. The first two sums in \eqref{ex33} are
also finite, because $u\in\ell^2(\N,\E)$ and $v\in\ell^2(\N_0,\E)$.
Thus $T$ maps $\h_m$ linearly into itself.

Applying $T$ leaves the squared input norm unchanged and increases
the squared state norm by $\|Ch\|^2$. More exactly, for the third sum in
\eqref{ex33}, the relations \eqref{ex34} give
\begin{align*}
\sum_{i\ge1}i\|d_i(Th)\|^2-\sum_{i\ge1}i\|d_i(h)\|^2
 &=\sum_{j\ge0}(j+1)\|d_j(h)\|^2-\sum_{j\ge1}j\|d_j(h)\|^2\\
 &=\sum_{j\ge0}\|d_j(h)\|^2.
\end{align*}
It follows that
\begin{equation}\label{ex35}
a(h):=\|Th\|_m^2-\|h\|_m^2
     =\|Ch\|^2+\frac1m\sum_{i\ge0}\|d_i(h)\|^2\ge0.
\end{equation}

Write $\|u\|_2$ and $\|v\|_2$ for the unweighted sequence norms. To
get the bound for $T$, we first have by iterating \eqref{ex32} that
$$
 Ch=\sum_{i=0}^{j-1}U^iEu_i+U^jv_j
 \qquad(h\in\h_m,\ j\ge1).
$$
Among the first $m$ states, choose $v_j$ with
$\|v_j\|\le m^{-1/2}\|v\|_2$.
Since $\|U\|=1$ and $\|E\|\le1$, the Cauchy--Schwarz inequality gives
$$
 \|Ch\|\le\sqrt m\,\|u\|_2+\frac{\|v\|_2}{\sqrt m}
       \le\sqrt{\frac{2}{m}}\,\|h\|_m.
$$
On the other hand, we have
$$
 \sum_{i\ge0}\|d_i(h)\|^2
 \le 2\big(\|u\|_2^2+\|v\|_2^2\big)\le2\|h\|_m^2.
$$
Thus we infer from \eqref{ex35} that $T$ is bounded and expansive,
with $\|T\|^2\le1+4m^{-1}$.

Now apply \eqref{ex35} to $Th$. The first term is again $\|Ch\|^2$.
The sum contains one additional term,
$\|d_0(Th)\|^2=\|Ch\|^2$, by \eqref{ex34}. Hence
\begin{equation}\label{ex36}
 \langle\Delta_2(T)h,h\rangle_m
     =a(Th)-a(h)=\frac{1}{m}\|Ch\|^2\qquad(h\in\h_m),
\end{equation}
which gives $\Delta_2(T)=m^{-1}C^*C$. Since
$a(h)=\langle\Delta_1(T)h,h\rangle_m$, relations \eqref{ex35}
and \eqref{ex36} lead to $0\le\Delta_2(T)\le m^{-1}\Delta_1(T)$.
By \eqref{ex34} we have $CTh=UCh$, where $U$ is unitary.
Replacing $h$ by $Th$ in \eqref{ex36} therefore yields
$T^*\Delta_2(T)T=\Delta_2(T)$, which means that $T$ is a $3$-isometry.
Now, for a given $\varepsilon>0$, choosing $m$ with
$m^{-1}\le\min\{\varepsilon,4^{-1}(2\varepsilon+\varepsilon^2)\}$
gives $\|T\|\le1+\varepsilon$ and
$\Delta_2(T)\le\varepsilon\Delta_1(T)$.

Next we prove that $T$ is analytic. Indeed, every vector in $T\h_m$
has first input zero. Conversely, if $h=(u,v)\in\h_m$ with $u_0=0$,
the pair $h'$ with inputs $(u_1,u_2,\ldots)$ and states $(v_2,v_3,\ldots)$
satisfies \eqref{ex32}, and deleting the first entries decreases the
weights in the last sum of \eqref{ex33}. Therefore $h'\in\h_m$ and
$Th'=h$ because $Eu_1+Uv_2=v_1$.

For $e\in\E$ put $g_e=((e,0,\ldots),(0,0,\ldots))$.
The coordinate $u_0$ of $u$ enters only the first sum of \eqref{ex33}, so
$h=g_{u_0}\oplus(h-g_{u_0})$ is an orthogonal splitting with
$h-g_{u_0}\in T\h_m$. Hence
\begin{equation}\label{ex37}
 \n(T^*)=\h_m\ominus\R(T)=\{g_e:e\in\E\},\qquad
 \|g_e\|_m=m\|e\|\quad(e\in\E).
\end{equation}
Clearly, $\Dim\n(T^*)=\aleph_0$. Moreover, since
$Cg_{e_1}=Ee_1=(1-2^{3/4})e_1\ne0$, we infer from \eqref{ex36}
that $\Delta_2(T)\ne0$, so $T$ is a strict $3$-isometry.
Also, if $h\in\bigcap_{n\ge0}T^n\h_m$, its first $n$ inputs vanish
for every $n$, hence $u=0$ in $h$. By \eqref{ex32} we have $v_i=Uv_{i+1}$,
so $\|v_i\|=\|v_{i+1}\|$ for every $i\ge1$.
As $\sum_{i\ge1}\|v_i\|^2<\infty$, it follows that $v_i=0$ for
$i\ge1$, that is, $v=0$. Hence $h=0$, which means that $T$ is analytic.

To prove the last assertion in \eqref{ex31}, observe that at position $n$
in \eqref{ex32} we have
$v_n(n)=(1-p_{n+1}p_n^{-1})u_n(n)+v_{n+1}(n+1)$, while
$d_n(h)(n)=u_n(n)+v_{n+1}(n+1)$. Eliminating $u_n(n)$ yields
\begin{equation}\label{ex38}
 p_{n+1}v_{n+1}(n+1)-p_nv_n(n)
      =(p_{n+1}-p_n)d_n(h)(n)\qquad(n\ge1).
\end{equation}
The mean value theorem gives $0<p_{n+1}-p_n\le(3/4)n^{-1/4}$, and
\begin{align*}
 \sum_{n\ge1}|(p_{n+1}-p_n)d_n(h)(n)|
 &\le\left(\sum_{n\ge1}\frac{(p_{n+1}-p_n)^2}{n}\right)^{1/2}
      \left(\sum_{n\ge1}n\|d_n(h)\|^2\right)^{1/2}\\
 &\le\frac{3\sqrt m}{4}\left(\sum_{n\ge1}\frac{1}{n^{3/2}}\right)^{1/2}
      \|h\|_m\qquad(h\in\h_m).
\end{align*}
Summing \eqref{ex38} from $n=1$ to $N-1$ and letting $N\to\infty$
gives a linear functional $F\colon\h_m\to\C$, namely
\begin{equation}\label{ex39}
 F(h)=\lim_{N\to\infty}p_Nv_N(N)
     =v_1(1)+\sum_{n\ge1}(p_{n+1}-p_n)d_n(h)(n).
\end{equation}
The preceding estimate together with $|v_1(1)|\le\|h\|_m$ proves
that $F$ is continuous. The vector $g_e$ has zero states. Each
application of $T$ inserts one new first state and moves the preceding
states up one level. Thus the states of $T^qg_e$ vanish at every
level $n>q$. The limit in \eqref{ex39} gives $F(T^qg_e)=0$ for
every $e\in\E$ and $q\ge0$. By \eqref{ex37} and the continuity
of $F$, we get $[\n(T^*)]_T\subseteq\n(F)$.

Finally, we take $h_0=(u,v)$ with $u_0=0$ and
$$
v_n=p_n^{-1}e_n,\qquad u_n=-p_{n+1}^{-1}e_n
\qquad(n\ge1).
$$
Since $Uv_{n+1}=p_{n+1}^{-1}e_n$, we have $d_n(h_0)=0$ for all
$n\ge1$ and
$$
Eu_n+Uv_{n+1}
=p_{n+1}^{-1}\left[-\left(1-\frac{p_{n+1}}{p_n}\right)+1\right]e_n
=p_n^{-1}e_n=v_n .
$$
Both sequences $u=(u_n)_{n\ge0}$ and $v=(v_n)_{n\ge1}$ are square
summable because
$$
\sum_{n\ge1}\frac{1}{p_n^2}=\sum_{n\ge1}\frac{1}{n^{3/2}}<\infty .
$$
Thus $h_0\in\h_m$, and for this vector $p_nv_n(n)=1$ for $n\ge1$,
so by \eqref{ex39} we have $F(h_0)=1$. But it follows from
\eqref{ex37} and the preceding argument that $F$ vanishes on
$[\n(T^*)]_T=\bigvee_{j\ge0}T^j\n(T^*)$. Hence this span is a proper
subspace of $\h_m$, which proves the second assertion in \eqref{ex31}.
\end{proof}

\begin{remark}\label{rem:subbrownian}
The last condition in Proposition~\ref{prop:ex}, written as
$T^*\Delta_1(T)T\le(1+\varepsilon)\Delta_1(T)$, is the defining
estimate for a sub-Brownian $3$-isometry with constant $1+\varepsilon$,
as in \cite{CSbrown}. Thus Proposition~\ref{prop:ex} shows, in
particular, that there are analytic sub-Brownian $3$-isometries
(necessarily expansive) without the wandering subspace property.

Moreover, \cite[Theorem~4.3]{ACT} applies to an analytic expansive
$m$-isometry whose wandering subspace fails to generate. The operator
just constructed satisfies these hypotheses with isometric order
three. Consequently, $\h_m\ominus[\n(T^*)]_T$ is infinite-dimensional.
Since $T$ has a $3$-Brownian unitary extension $B$ by \cite{CSbrown},
the invariant restriction $B|_{\h_m}=T$ shows that the Wold-type
decomposition of $3$-Brownian unitaries \cite[Corollary~3.2]{SuciuWold}
need not be hereditary.
\end{remark}

\begin{remark}\label{rem:finiteinputs}
Consider the construction in the proof of Proposition~\ref{prop:ex}
with $m$ fixed. We can say more about its restrictions to
finite-dimensional inputs. Choose an enumeration $(j_k)_{k\ge1}$ of
$\Z$ with $j_1=1$. For $r\ge1$ put
$E_r=\Span\{e_{j_1},\ldots,e_{j_r}\}\subset\E$ and allow only
inputs from $E_r$ at every level. The resulting space is
$$
\ka_r=\{(u,v)\in\h_m:u_i\in E_r\text{ for }i\ge0\}.
$$
It is closed in $\h_m$ because each input evaluation is continuous
and $E_r$ is closed. Also, $T\ka_r\subset\ka_r$ because $T$ inserts
a zero input and shifts the other inputs. Write
$T_r=T|_{\ka_r}\colon\ka_r\to\ka_r$. Then
$$
T_r\ka_r=\{(u,v)\in\ka_r:u_0=0\},\qquad
\n(T_r^*)=\{g_e:e\in E_r\},
$$
and $\Dim\n(T_r^*)=r$.

Indeed, deleting the first input and state, as in the proof of
Proposition~\ref{prop:ex}, preserves the condition that all inputs belong
to $E_r$. The orthogonal splitting $h=g_{u_0}+(h-g_{u_0})$ therefore
takes place within $\ka_r$.

Each $T_r$ is analytic, since $T_r^p\ka_r\subset T^p\h_m$ for all
$p$. Its orbit norms are exactly the corresponding orbit norms for
$T$ on $\h_m$, so $T_r$ is an expansive $3$-isometry. The vector
$g_{e_1}$ belongs to every $\ka_r$ and \eqref{ex36} gives
$\langle\Delta_2(T_r)g_{e_1},g_{e_1}\rangle_m=m^{-1}\|Ee_1\|^2>0$.
Thus each $T_r$ also has strict order three. Theorem~\ref{te22} applied to
$T_r$ on $\ka_r$ gives
$$
\ka_r=[\{g_e:e\in E_r\}]_{T_r}.
$$
All these orbits agree with their $T$-orbits, hence
$\ka_r\subset[\n(T^*)]_T$.

For the reverse inclusion after taking the closure of the union
$\bigcup_{r\ge1}\ka_r$, fix $e\in\E$ and let $e^{(r)}$ be its
orthogonal projection onto $E_r$. For each fixed $p\ge0$, we have
$$
\|T^pg_{e^{(r)}}-T^pg_e\|_m
   \le m\|T^p\|\,\|e^{(r)}-e\|\longrightarrow0
   \qquad(r\to\infty).
$$
But $T^pg_{e^{(r)}}\in\ka_r$, and the spaces $\ka_r$ increase
with $r$, so the closure of their union is a closed subspace containing
all these translates. Thus
$$
\overline{\bigcup_{r\ge1}\ka_r}=[\n(T^*)]_T .
$$
For every $h$ in this closed subspace, $F(h)=0$, and for $h_0$ from
the preceding proof,
$$
1=|F(h_0-h)|\le\|F\|\,\|h_0-h\|_m .
$$
Taking the infimum over $h$ gives
$$
\operatorname{dist}\left(h_0,\overline{\bigcup_{r\ge1}\ka_r}\right)
   \ge\|F\|^{-1}>0.
$$
Thus every finite-input restriction is generated by its wandering
vectors, and the explicitly given vector $h_0$ lies at positive
distance from the closed union of these subspaces.
\end{remark}

\begingroup
\hypersetup{urlcolor=black}

\endgroup

\end{document}